\documentclass[a4paper,11pt]{amsart}
\usepackage{wliu}
\hypersetup{
  pdftitle={Effective bounds for abelian automorphisms of threefolds of general type},
  pdfauthor={Yong Hu and Wenfei Liu}
}

\title[Abelian automorphisms of threefolds]{On effective bounds for abelian automorphisms of threefolds of general type}

\author{Yong Hu}
\author{Wenfei Liu}
\date{\today}
	
\address[Yong Hu]{School of Mathematical Sciences, Shanghai Jiao Tong University, 800 Dongchuan Road, Shanghai 200240, People's Republic of China}
\email{yonghu@sjtu.edu.cn}
\address[Wenfei Liu]{School of Mathematical Sciences, Xiamen University, Ximing South Road 422, Xiamen 361005, People's Republic of China}
\email{wliu@xmu.edu.cn}

\newif\ifshowchanges
\showchangestrue
\hypersetup{linkcolor=black,citecolor=black,urlcolor=black}
\ifshowchanges
  \newcommand{\revdel}[1]{{\color{red}\hypersetup{linkcolor=red,citecolor=red}#1}}
  
\else
  \newcommand{\revdel}[1]{\ignorespaces}
  
\fi

\begin{document}
\begin{abstract}
For minimal threefolds $X$ of general type on the Noether
line, we prove the sharp bounds
$$
|A|\leq\frac{1225}{4}K_X^3+\frac{3675}{2}
$$ for abelian subgroups
$A\subset\Bir(X)$ and
$$
|C|\leq\frac{1225}{4}K_X^3+\frac{3535}{2}
$$ for cyclic subgroups.
We classify
the canonical models on which equality is attained. Moreover, each bound is
attained for every geometric genus $p_g=12r-2$, $r\geq2$. In the abelian equality examples, we exhibit an invariant surface and an invariant curve on which the induced groups attain the sharp abelian bounds in dimensions $2$ and $1$, respectively.
Furthermore, we give an explicit numerical specialization of Gang Xiao's estimate for arbitrary minimal threefolds of general type.
\end{abstract}
\maketitle
\tableofcontents

\section{Introduction}

\subsection{Motivation and the main result} Bounding automorphism groups of varieties of general type in terms of
canonical volume is a classical problem. Adolf Hurwitz~\cite{Hur93} proved that
$|\Aut(C)|\leq84(g-1)$ for every smooth complex curve $C$ of genus
$g\geq2$. Colin Maclachlan~\cite{Mac65} obtained the sharp bound
$4g+4$ for abelian subgroups. In dimension two, Gang Xiao~\cite{Xiao90}
proved a linear bound for abelian automorphism groups of minimal surfaces
of general type. Zhi-Jie Chen~\cite{Che94} established the sharp bound
$|G|\leq\frac{25}{2}K_S^2+100$ for abelian automorphism groups of
genus-two fibrations. Xin L\"u and Sheng-Li Tan~\cite[Theorem~A]{LT25}
proved that the same bound holds for all minimal surfaces $S$ of general
type with $p_g(S)>6$; equality forces $S$ to lie on the Noether line
$K_S^2=2p_g(S)-4$. In every dimension, Christopher Derek Hacon, James McKernan,
and Chenyang Xu~\cite{HMX13} showed that for every variety $X$ of general type, 
$|\Bir(X)|$ is bounded linearly by the canonical volume, with a
constant depending only on the dimension.

Our main result gives sharp bounds for abelian and cyclic birational
automorphism groups of minimal threefolds on the  Noether line
$K_X^3=\frac43p_g(X)-\frac{10}{3}$. For the history of the Noether inequality and the related classification results for threefolds of general type, we refer the reader to  \cite{CCJ20}, \cite{CHJ25}, \cite{HZ25} and \cite{CHPZ24}.            
\begin{thm}\label{thm: main}
Let $X$ be a minimal threefold of general type satisfying
$K_X^3=\frac43p_g(X)-\frac{10}{3}$. Then
\begin{enumerate}
\item\label{itm: main abelian}
For every abelian subgroup $A\subset\Bir(X)$,
\[
 |A|\leq\frac{1225}{4}K_X^3+\frac{3675}{2}.
\]
Equality is attained by some such $A$ if and only if
$p_g(X)=12r-2$ for some integer $r\geq2$ and $X$ has the same
canonical model as $X_A(4r,r)$ in Example~\ref{ex: abelian champion}.

\item\label{itm: main cyclic}
For every cyclic subgroup $C\subset\Bir(X)$,
\[
 |C|\leq\frac{1225}{4}K_X^3+\frac{3535}{2}.
\]
Equality is attained by some such $C$ if and only if
$p_g(X)=12r-2$ for some integer $r\geq2$ and $X$ has the same
canonical model as $X_C(4r,r)$ in Example~\ref{ex: cyclic champion}.
\end{enumerate}
\end{thm}
Thus both bounds are attained in every genus $p_g=12r-2$, $r\geq2$,
and the equality cases are classified up to isomorphism of canonical
models. Corollary~\ref{cor: all Noether line} gives both bounds.
The equality cases in parts~(\ref{itm: main abelian}) and
(\ref{itm: main cyclic}) follow from Theorems~\ref{thm: abelian} and
\ref{thm: cyclic}, respectively.

Motivated by the surface result of Xin L\"u and Sheng-Li Tan, we ask the
following question.
\begin{ques}\label{ques: large geometric genus}
Do the bounds of Theorem~\ref{thm: main} hold for all
minimal threefolds of general type with sufficiently large $p_g$?
\end{ques}

For smooth minimal threefolds of general type, Jin-Xing Cai~\cite[Theorem~3.0]{Cai95}
proved a linear bound for abelian automorphism groups with an unspecified
constant. In Section~\ref{sec: general explicit bound}, we
carry out Gang Xiao's idea ~\cite[Theorems~1 and~2]{Xiao96} for arbitrary minimal threefolds of general type,
obtaining an unrealistically large explicit constant.         

\subsection{Idea of the proof}
The proof reduces the automorphism problem to a calculation with
exponent lattices. By \cite{CP23,CHPZ24}, canonical models on the Noether line with $p_g\geq5$, up to a crepant birational morphism,
admit Gorenstein regular simple fibrations in $(1,2)$-surfaces
$f\colon X(d,d_0)\to\PP^1$, embedded as hypersurfaces in a toric
fourfold $\FF\to\PP^1$. These models have $K_X^3=4d-6$ and
normal-form equations
\[
 P=z^2+y^5+\sum_{a+b+2c=10,\ c<4}
 f_{a,b,c}(t_0,t_1)x_0^a x_1^b y^c=0,
\]
where $\deg f_{a,b,c}=a(d_0-d)+b(2d-d_0)$.
Proposition~\ref{prop: linear action} lifts every automorphism to a
coordinate transformation preserving the two gradings. If an abelian
subgroup $A$ has cyclic image on $\PP^1$,
Lemma~\ref{lem: diagonalization} gives simultaneous diagonal
coordinates in which every element has the form
\[
 (t_0,t_1,x_0,x_1,y,z)\longmapsto
 (\tau t_0,t_1,\alpha x_0,\beta x_1,y,z).
\]
Each nonzero monomial
$t_0^k t_1^{\ell-k}x_0^a x_1^b y^c$ in the equation then imposes
the relation $\tau^k\alpha^a\beta^b=1$.

Let $\mathcal S\subset\ZZ^3$ be the set of exponent vectors $(a,b,k)$
of these monomials, excluding $z^2$ and $y^5$, and put
$L=\langle\mathcal S\rangle_{\ZZ}$. The fixed terms $z^2,y^5$
provide reference exponents equal to zero. Lemma~\ref{lem: support lattice}
therefore identifies the full normalized diagonal group as
\[
 D_X=\operatorname{Hom}(\ZZ^3/L,\CC^*),\qquad
 |A|\leq |D_X|=[\ZZ^3:L].
\]
The coefficient degrees place $\mathcal S$ in the explicit polytope
\eqref{eq: support polytope}. Since $[\ZZ^3:L]$ divides the absolute
determinant of any three independent support vectors, a volume
estimate gives $|A|\leq1225d$. If the base image is noncyclic,
it is a Klein-four group, and Lemma~\ref{lem: noncyclic base} gives
the stronger bound $|A|\leq400$.

The difference between the abelian and cyclic bounds comes from the
equality analysis in Lemma~\ref{lem: determinant gap}. The abelian
bound can be attained only when $d=4r$ and $d_0=r$. Away from this
boundary, the determinant estimate gives $|D_X|<1225d-70$.
At the boundary, the abelian equality model has
\[
 D_{X_A}\cong C_{70r}\times C_{70},\qquad
 |D_{X_A}|=4900r,\qquad \exp(D_{X_A})=70r.
\]
The cyclic subgroups of $D_{X_A}$ are therefore too small to attain the cyclic
bound. For the remaining supports, a refined determinant estimate
gives the bound $1225d-70$. The equality analysis singles out
$X_C$, completing the classification in
Theorems~\ref{thm: abelian} and \ref{thm: cyclic}.

To pass from these fibrations to all minimal threefolds on the
 Noether line, Lemma~\ref{lem: equivariant canonical reduction}
identifies the automorphism group of the canonical model with that
of its crepant simple-fibration model when $p_g\geq5$.
Lemma~\ref{lem: genus four}, using \cite{CHJ25}, treats $p_g=4$
separately. Corollary~\ref{cor: all Noether line} combines these
arguments and substitutes $d=(K_X^3+6)/4$ to obtain
Theorem~\ref{thm: main} in every possible geometric genus.

The equality examples also relate constructions in lower dimensions.
Both threefold fibrations are isotrivial, with general fibers isomorphic
to the surface constructed by J\'anos Koll\'ar~\cite[Appendix, Example~A.2]{CCJ20}.
See Remark~\ref{rmk: champion moduli}, which also locates the canonical
models in the moduli space. In a different
direction, Proposition~\ref{prop: equality surface and curve} exhibits
an invariant chain in the abelian equality model,
\[
 C=\{x_0=y=0\}\subset S=\{x_0=0\}\subset X_A,
\]
where $S$ is the equality surface described by Zhi-Jie Chen and by Xin L\"u
and Sheng-Li Tan, and $C$ attains the sharp abelian curve bound.
Restriction of the distinguished abelian group to $S$ and then to $C$
has kernels of orders seven and five,
respectively. Combined with adjunction, these maps recover the
surface and threefold equality formulas from the curve equality.

The paper is organized as follows. Section~\ref{sec: sharp Noether bounds}
develops the geometry and automorphism actions of regular simple
$(1,2)$-fibrations, proves the sharp abelian and cyclic bounds and
their equality statements, and treats the small genera needed for
Theorem~\ref{thm: main}. Section~\ref{sec: general explicit bound}
then derives a complementary explicit bound for arbitrary minimal
threefolds of general type from Gang Xiao's estimate.

\begin{nota}
    We work over $\CC$. Varieties are integral and projective unless
    stated otherwise. A minimal threefold has $\QQ$-factorial terminal
    singularities and nef canonical divisor. The intermediate toric
    models used below are allowed to have canonical singularities.
    For a variety $X$, we use $\Aut(X)$ to denote the group of (biregular) automorphisms of $X$. We write $\Bir(X)$ for the group of
    birational automorphisms of $X$. If $X$ is of general type, then
    $\Bir(X)=\Aut(X_\can)$, where $X_\can$ is its canonical model.
\end{nota}

\noindent{\bf Acknowledgement and AI disclosure.}  We would like to thank Meng Chen and Hang Zhao for their interest in this project.

The statement of Theorem~\ref{thm: main} and the equality examples
were discovered by the authors. After a first version of the proof was written, we used AI to polish the exposition and to streamline the arguments. 

\begingroup\emergencystretch=2em
This work was supported by National Key Research and Development Program of China \#2023YFA1010600.
Yong Hu was supported by NSFC grant (no.~12571044) and NSFC for Young Scientists Fund (B) (no.~12622102). Wenfei Liu was supported by the NSFC (no.~12571046). We acknowledge the financial support for this collaboration
provided by the Tianyuan Mathematical Center in Southeast China.
\par\endgroup

\section[Sharp bounds on the Noether line]{Sharp bounds on the Noether line}
\label{sec: sharp Noether bounds}
The paper \cite{CP23} constructs Gorenstein regular simple fibrations in
$(1,2)$-surfaces on the Noether line, and \cite{CHPZ24} relates
canonical threefolds on the (refined) Noether line to simple fibrations.
We first work with the Gorenstein toric family $X(d,d_0)$ of
\cite{CP23} with nef and big canonical class, and then pass to arbitrary
canonical models on the  Noether line.

\subsection{Regular simple \texorpdfstring{$(1,2)$}{(1,2)}-fibrations}\label{sec: (1,2)-fibration}
In this subsection, we take a pair of integers $d,d_0$ satisfying
\begin{equation}\label{eq: d and d_0}
 d\geq3,\qquad \max\{2,d/4\}\leq d_0\leq3d/2.
\end{equation}
A Gorenstein regular simple fibration $X:=X(d, d_0)$ of type $(d,d_0)$ is a hypersurface
with canonical singularities in the toric fourfold
$\FF:=\FF(d, d_0)$, which is a weighted projective \(3\)-space bundle over \(\mathbb P^1\), with fiber \(\mathbb P(1,1,2,5)\).  Explicitly, $\FF(d, d_0)$ is the toric quotient
\[
\mathbb F(d;d_0)=
\frac{(\mathbb C^2\setminus\{0\})\times
(\mathbb C^4\setminus\{0\})}{(\mathbb C^*)^2},
\]
with coordinates \((t_0,t_1;x_0,x_1,y,z)\) and action
\[
(\lambda,\mu)\cdot(t_0,t_1;x_0,x_1,y,z)
=
\bigl(
\lambda t_0,\lambda t_1;\
\lambda^{d-d_0}\mu x_0,\
\lambda^{d_0-2d}\mu x_1,\
\mu^2y,\mu^5z
\bigr).
\]
Table~\ref{tab: cox weights} records the Cox weights~\cite{CP23} of the
$(\CC^*)^2$-action on $\mathbb A^6$.

\begin{table}[H]
\centering
\begin{tabular}{|c|c|c|c|c|c|c|}
\hline
coordinates & $t_0$ & $t_1$ &  $x_0$ & $x_1$ & $y$ & $z$\\
\hline
$\wt_F$& $1$ & $1$ & $d-d_0$ & $d_0-2d$ & $0$ & $0$\\
\hline
$\wt_H$&$0$ & $0$ & $1$ & $1$ & $2$ & $5$ \\
\hline
\end{tabular}
\caption{Cox weights of the $(\CC^*)^2$-action on $\mathbb A^6$}\label{tab: cox weights}
\end{table}

The projection
\[
f_{\mathbb F}\colon\mathbb F\longrightarrow\mathbb P^1,
\qquad
(t_0,t_1;x_0,x_1,y,z)\longmapsto[t_0:t_1]
\]
has fibers $\mathbb P(1,1,2,5)$.

With respect to the $(\CC^*)^2$-action, the threefold $X(d,d_0)\subset\mathbb F$
is a hypersurface of bidegree $(0,10)$ with equation
\begin{equation}\label{eq: equation of X}
z^2+y^5+\sum_{\substack{a+b+2c=10\\c<5}}
f_{a,b,c}(t_0,t_1)x_0^{a}x_1^{b}y^c=0,
\end{equation}
where $f_{a,b,c}(t_0, t_1)$, if nonzero, is a homogeneous polynomial with degree
\begin{equation}\label{eq: degree c}
\deg f_{a,b,c}
=-a\wt_F(x_0)-b\wt_F(x_1)
=a(d_0-d)+b(2d-d_0).
\end{equation}
Consequently, its fibers over \(\mathbb P^1\) are degree \(10\) hypersurfaces in \(\mathbb P(1,1,2,5)\).

After replacing $y$ by $y+q(t_0,t_1,x_0,x_1)$, where $q$ has weights $\wt_i(q)=\wt_i(y)$ for $i\in \{F, H\}$, we may assume that $f_{a,b,4}=0$ for all
$a,b$. The equation of $X$ is in \emph{normal form} if
$f_{a,b,4}=0$ for all $a,b$. We henceforth assume that the equation of $X$ is in normal form.

For $\rho\in\{t_0,t_1,x_0,x_1,y,z\}$, let $D_\rho=\{\rho=0\}$
be the corresponding torus-invariant divisor on $\FF$. Then
\[
K_{\FF} = -(D_{t_0} + D_{t_1} + D_{x_0} + D_{x_1} +D_{y} + D_z).
\]
Let $F=D_{t_0}$ and $H=D_{x_0}+(d_0-d)F$. Then we have the following linear equivalences:
\begin{align*}
&D_{t_0}\sim D_{t_1}\sim F,\quad D_{x_0} \sim H+(d-d_0)F, \quad D_{x_1} \sim H +(d_0-2d)F,\\
&D_y\sim 2H,\quad D_z\sim 5H,\quad X\sim 10H.
\end{align*}
It follows that
\[
K_\FF\sim -9H + (d-2) F, \quad K_X\sim (K_\FF+X)|_X = (H+(d-2)F)|_X.
\]
Note that $f_{\FF}\colon \FF\rightarrow \PP^1$ is a $\PP(1,1,2,5)$-bundle. For any $t\in \PP^1$, one has
\[
\sO_{\FF}(mH)|_{f_{\FF}^*t} \cong \sO_{\PP(1,1,2,5)}(m).
\]
For any $i<3$ and $m<0$, we have $H^i(\sO_{\PP(1,1,2,5)}(m)) = 0$, and hence 
\[
R^i f_{\FF*}\sO_{\FF}(mH+nF)=R^i f_{\FF*}\sO_{\FF}(mH)\otimes\sO_{\PP^1}(n) =0,
\]
where $n$ is any integer. Using the Leray spectral sequence, one has then $H^i(\FF, mH+nF)=0$ for any $m\in \ZZ_{<0}$, $n\in \ZZ$, and $0\leq i<3$. In particular, for any $m<10, \, n\in \ZZ$, and $0\leq i\leq 2$,
\begin{equation}\label{eq: vanishing -X+mH+nF}
H^i(\FF, -X+mH+nF)=H^i(\FF, -(10-m)H+nF)=0.
\end{equation}
By \cite[Lemma~1.8, Theorem~1.11 and \S1.3]{CP23}, $K_X$ is nef and big,
and it is ample if $d_0\geq3$. The invariants are
\begin{equation}\label{eq: invariants in d}
p_g(X)=3d-2,\quad q(X)=h^2(\CO_X)=0,\quad
K_X^3=4d-6=\frac{4p_g(X)-10}{3}.
\end{equation}
By the vanishing of $H^1(\FF, K_\FF)$, we have a short exact sequence
\begin{equation}\label{eq: basis H0(K_X)}
0\rightarrow H^0(\FF, K_\FF)\rightarrow H^0(\FF, K_\FF+X)\rightarrow H^0(X, K_X)\rightarrow 0
\end{equation}
and identify the following generators of $H^0(\FF, K_\FF+X)\cong H^0(X, K_X)$:
\begin{equation}\label{eq: basis K_X}
\begin{split}
& t_0^it_1^{d_0-2-i}x_0,\quad 0\leq i\leq d_0-2, \\
& t_0^i t_1^{3d-d_0-2-i}x_1, \quad 0\leq i\leq 3d-d_0-2.
\end{split}
\end{equation}
The base locus of $|K_X|$ is a section of $f\colon X\to\PP^1$.
Put $e=3d-2d_0$ and let $\Sigma_e$ be the Hirzebruch surface with
negative section $\bfs=(x_1=0)$ and ruling fiber $\bfl=(t_0=0)$.
The displayed basis \eqref{eq: basis K_X} identifies
\[
 H^0(X,K_X)=H^0(\Sigma_e,\bfs+(e+d_0-2)\bfl).
\]
For $d_0\geq3$, this embeds $\Sigma_e$ as the canonical image.
For $d_0=2$, it contracts $\bfs$ and the image is a rational normal
cone \cite[Proposition~5.8]{CHPZ24}.

Only the ruling of the canonical image and the induced base action
will be needed below. Lemma~\ref{lem: AutX preserve (1,2)-fibration}
shows that every automorphism of $X$ preserves $f\colon X\to\PP^1$.
\begin{nota}\label{nota: induced automorphism groups}
For $A\subset\Aut(X)$, let $A(\PP^1)$ be its image of the natural map $A\rightarrow \Aut(\PP^1)$ and let $A_{\PP^1}$ be the kernel. Thus
\[
 1\longrightarrow A_{\PP^1}\longrightarrow A
 \longrightarrow A(\PP^1)\longrightarrow1.
\]
\end{nota}

\subsection{The automorphism group of a simple \texorpdfstring{$(1,2)$}{(1,2)}-fibration acts linearly}
Here linearity initially means preservation of the Cox grading. Ordinary
linearity on the coordinate blocks follows after a single change of
coordinates.

\begin{lemma}\label{lem: AutX preserve (1,2)-fibration}
Every automorphism of $X$ preserves $f\colon X\to\PP^1$ and the divisor
classes $F|_X$ and $H|_X$.
\end{lemma}
\begin{proof}
Let $\sigma\colon X\to X$ be an automorphism of $X$. If $d_0\geq3$, the canonical image is $\Sigma_e$ with polarization
$L=\bfs+(e+d_0-2)\bfl$. For $e>0$, its ruling is unique.
For $e=0$, the degrees of $L$ on the two rulings are $1$ and
$d_0-2\geq4$, so they cannot be exchanged. If $d_0=2$, the canonical
image is a rational normal cone, whose ruling is again intrinsic.
Thus $f$ is preserved, giving $\sigma^*F|_X\sim F|_X$. The identity
$K_X\sim(H+(d-2)F)|_X$ then gives $\sigma^*H|_X\sim H|_X$.
\end{proof}

\begin{prop}\label{prop: linear action}
Equip the polynomial ring $S=\mathbb C[t_0,t_1,x_0,x_1,y,z]$ with the \(\mathbb Z^2\)-grading given as in Table~\ref{tab: cox weights}.
Define
\[
\widehat G=
\left\{
\phi\in\operatorname{Aut}_{\mathbb Z^2}(S)\,\middle|\,
\phi(P)\in\mathbb C^*P
\right\},
\]
where \(\operatorname{Aut}_{\mathbb Z^2}(S)\) denotes the group of \(\mathbb C\)-algebra automorphisms preserving every homogeneous component of \(S\), and $P$ is the defining equation of $X$.

Then descent to \(\mathbb F\) followed by restriction to \(X\) gives an exact sequence
\[
1\longrightarrow(\mathbb C^*)^2
\longrightarrow\widehat G
\longrightarrow\operatorname{Aut}(X)
\longrightarrow1.
\]
In particular, every automorphism of \(X\) admits a bigraded lift to \(S\) preserving \((P)\), and any two such lifts differ by an element of the grading torus $(\CC^*)^2$.
\end{prop}
\begin{proof}
We first verify that every $\phi\in\widehat G$ preserves the toric
open set $\CC^6\setminus (V(t_0,t_1)\cup V(x_0,x_1,y,z))$.  The weights in Table~\ref{tab: cox weights} force
\[
\begin{aligned}
 &(t_0,t_1)^T\longmapsto M(t_0,t_1)^T,\\
 &x_1\longmapsto v x_1,\qquad
 x_0\longmapsto u x_0+h(t_0,t_1)x_1\quad(e>0),\\
 &y\longmapsto\beta y+q_2(t,x),\qquad
 z\longmapsto\gamma z+q_5(t,x,y),
\end{aligned}
\]
where $M\in\GL(2,\CC)$, $u,v,\beta,\gamma\in\CC^*$,
$\deg h=e$, and $q_i$ has bidegree $(0,i)$. If $e=0$, the
$x$-block is instead an invertible constant matrix.
Indeed, the second weights $\wt_H$ give the indicated triangular order,
and the first weights $\wt_F$ allow only the displayed shear in the
$x$-block. Applying the same argument to $\phi^{-1}$ shows that
the diagonal coefficients and the constant blocks are invertible.
Thus the $x$-block is invertible on every fiber. Moreover,
$q_2$ and $q_5$ vanish when all the fiber coordinates $x_0,x_1, y, z$ vanish,
since their second weights $\wt_H$ are positive. Consequently $\phi$
and $\phi^{-1}$ preserve both $V(t_0,t_1)$ and
$V(x_0,x_1,y,z)$, and hence their union. Since a bigraded map
commutes with the grading torus, it descends to $\FF$.
The relation $\phi(P)\in\CC^*P$ then shows that it preserves $X$,
giving a homomorphism $\widehat G\to\Aut(X)$.

We first show the surjectivity of $\widehat G\rightarrow \Aut(X)$.  By \eqref{eq: vanishing -X+mH+nF}, restriction gives, for $n\in\ZZ$ and
$0\leq m<10$,
\begin{equation}\label{eq: low degree restriction}
 H^0(\FF,nF+mH)\xrightarrow{\sim}H^0(X,nF+mH).
\end{equation}
For $\sigma\in \Aut(X)$, choose isomorphisms \(\sigma^*\mathcal O_X(F)\cong\mathcal O_X(F)\) and \(\sigma^*\mathcal O_X(H)\cong\mathcal O_X(H)\), and use their tensor products and duals to identify \(\sigma^*\mathcal O_X(aF+bH)\) with \(\mathcal O_X(aF+bH)\) for every \(a,b\in\mathbb Z\). 

By the restriction isomorphism \eqref{eq: low degree restriction}, the pullback of each coordinate section \(\rho\in\{t_0,t_1,x_0,x_1,y,z\}\) on \(X\) is the restriction of a unique polynomial $P_\rho\in S$ of the same bidegree. Sending each $\rho$ to $P_\rho$ defines a bigraded endomorphism \(\widetilde\sigma\colon S\to S\).  Applying the same construction to \(\sigma^{-1}\), with compatible inverse line bundle identifications, gives a lift $\widetilde{\tau}$ whose composition with \(\widetilde\sigma\) in either order fixes each coordinate $\rho$, by injectivity of restriction in its bidegree. Thus the two lifts $\widetilde{\tau}$ and $\widetilde{\sigma}$ are inverse automorphisms of \(S\).

Moreover, the kernel of restriction in degree $10H$ is $\CC P$, so $\widetilde\sigma(P)=cP$ for some $c\ne0$. Thus $\widetilde\sigma\in\widehat G$, and its descent, justified
above, restricts to $\sigma$ on $X$.

It remains to identify the kernel of $\widehat G\rightarrow \Aut(X)$. Let \(\phi\in\widehat G\) induce the identity on \(X\). The induced identifications of \(\mathcal O_X(F)\) and \(\mathcal O_X(H)\) with themselves are multiplication by scalars \(\lambda,\mu\in\mathbb C^*\), since \(H^0(X,\mathcal O_X^*)=\mathbb C^*\). Compatibility with tensor products therefore implies that \(\phi\) acts on restricted sections of bidegree \((a,b)\) by multiplication by \(\lambda^a\mu^b\). For each coordinate \(\rho\), injectivity of the restriction map \eqref{eq: low degree restriction} in degree \(\deg\rho=(a,b)\) gives
\[
\phi(\rho)=\lambda^a\mu^b\rho.
\]
Thus \(\phi\) belongs to the grading torus $(\CC^*)^2$. Conversely, every element of the grading torus acts trivially on \(\mathbb F\), and hence on \(X\). Consequently,
\[
\ker\bigl(\widehat G\longrightarrow\operatorname{Aut}(X)\bigr)
=(\mathbb C^*)^2,
\]
which completes the proof.
\end{proof}

\begin{lem}\label{lem: linear constant action}
After a fixed choice of
coordinates,  every automorphism $\sigma\in\Aut(X)$
admits a bigraded representative $\widetilde \sigma$
acting by constant linear transformations among coordinates of the
same bidegree:
\[
(t_0,t_1)^T\mapsto M(t_0,t_1)^T ,\qquad
y\longmapsto\beta y,\qquad
z\longmapsto\gamma z,
\]
and
\[
\begin{cases}
(x_0,x_1)\longmapsto (ux_0, vx_1),
& \text{if $e>0$},\\
(x_0,x_1)^T
\longmapsto
N(x_0,x_1)^T,
& \text{if $e=0$}
\end{cases}
\]
where $M, N\in \GL(2,\CC)$; 
this representative is unique modulo the grading
torus $(\CC^*)^2$.
\end{lem}
\begin{proof}

For $e>0$, a graded representative $\widetilde \sigma$ of an automorphism $\sigma\in \Aut(X)$ has the form
\begin{equation}\label{eq: lifted sigma}
\begin{aligned}
 & (t_0,t_1)^T\mapsto M(t_0,t_1)^T, \quad  x_1\mapsto v x_1, \quad  x_0\mapsto u x_0+h(t_0,t_1)x_1,\\
 & y \mapsto\beta y+q_2(t,x),\quad z\mapsto\gamma z+q_5(t,x,y).
\end{aligned}
\end{equation}
where \(M\in\operatorname{GL}_2(\mathbb C)\), \(u,v,\beta,\gamma\in\mathbb C^*\), $\deg h=e$, and $q_i$ has bidegree $(0,i)$. For $e=0$, the
$(x_0, x_1)$-coordinate block may instead be transformed by a constant invertible matrix.
Comparing the coefficients of $z$, $y^4$, $z^2$ and $y^5$ in
$\widetilde\sigma(P)=cP$ gives
\[
 q_5=q_2=0,\qquad \gamma^2=\beta^5=c.
\]

Put $E=f_*\omega_{X/\PP^1}$. Every automorphism of $X$
preserves $f$ and induces an automorphism of the base. The natural
pullback actions on the canonical sheaves of $X$ and $\PP^1$
therefore give $\omega_{X/\PP^1}$, and hence $E$, genuine
$\Aut(X)$-linearizations, compatible with composition.
If $e>0$, the unique maximal-degree line subbundle
\[
 L\simeq\sO_{\PP^1}(3d-d_0)\subset
 E\simeq\sO_{\PP^1}(3d-d_0)\oplus\sO_{\PP^1}(d_0)
\]
is intrinsic and invariant. Start with any splitting
$s\colon E/L\to E$ of the quotient map. Conjugating $s$ by the
linearized actions on $E$ and $E/L$ gives another splitting,
although the group acts nontrivially on the base.
Averaging these conjugates over the finite group $\Aut(X)$
produces an equivariant splitting, whose image is an invariant
complement to $L$. Relative to the original splitting, this
complement is the graph of a section of
\[
\mathcal{H}om(\sO_{\PP^1}(d_0),
                     \sO_{\PP^1}(3d-d_0))
 \simeq\sO_{\PP^1}(e).
\]
The corresponding single coordinate change
$x_0\mapsto x_0+h(t)x_1$, with $h$ homogeneous of degree $e$,
therefore removes all shear terms simultaneously.
If $e=0$, the $x$-coordinates already transform by constant
invertible matrices. In either case the action is linear on the
coordinate blocks, modulo the grading torus.

This representative is unique modulo the grading
torus $(\CC^*)^2$. Explicitly, if \(\widetilde\sigma_1,\widetilde\sigma_2\) represent the same \(\sigma\), then
\[
\widetilde\sigma_2
=g_{\lambda,\mu}\circ\widetilde\sigma_1
\]
for some \(\lambda,\mu\in\mathbb C^*\), where
\[
g_{\lambda,\mu}(t_0,t_1,x_0,x_1,y,z)
=
\bigl(
\lambda t_0,\lambda t_1,
\lambda^{d-d_0}\mu x_0,
\lambda^{d_0-2d}\mu x_1,
\mu^2y,\mu^5z
\bigr).
\]
These rescalings act trivially on \(\mathbb F\), so they do not change the induced automorphism of \(X\). Thus \(\sigma\) determines a unique coset of representatives modulo \((\mathbb C^*)^2\).
\end{proof}

\begin{lemma}[Diagonalization over a cyclic base image]
\label{lem: diagonalization}
Let $A\subset\Aut(X)$ be an abelian subgroup. If $A(\PP^1)$ is cyclic, possibly trivial, then there are normal-form coordinates in which $A$ is
diagonal. Each element $\sigma\in A$ then has a unique representative of the form
\begin{equation}\label{eq: normalized diagonal action}
 (t_0,t_1,x_0,x_1,y,z)\mapsto
 (\tau t_0,t_1,\alpha x_0,\beta x_1,y,z).
\end{equation}
\end{lemma}
\begin{proof}
By Lemma~\ref{lem: linear constant action}, choose normal-form
coordinates in which $A$ acts by constant linear transformations on
each coordinate block. Since $A(\PP^1)$ is cyclic, a further constant
change of $t_0,t_1$ makes the induced action on the base $\PP^1$  diagonal.

For each element of $A$, write $\beta,\gamma$ for the multipliers on $y,z$.
Comparing the coefficients of $z^2$ and $y^5$ gives $\gamma^2=\beta^5$.
Compose with a grading-torus element whose second parameter is
$\mu=\beta^2/\gamma$. Since $\gamma^2=\beta^5$, we have
\[
 \mu^2\beta=\frac{\beta^5}{\gamma^2}=1,\qquad
 \mu^5\gamma=\frac{\beta^{10}}{\gamma^4}=1.
\]
Thus the resulting representative fixes $y$ and $z$. Its first
grading-torus parameter is uniquely determined by requiring that
$t_1$ also be fixed. A grading-torus element fixing $t_1,y,z$
has $\lambda=1$ and $\mu^2=\mu^5=1$, hence $\mu=1$.
The normalized representative is therefore unique. Compositions
and inverses still fix $t_1,y,z$, so uniqueness shows that the
normalized representatives form a group isomorphic to $A$.
In particular, this is a finite abelian group of linear
actions on the coordinate blocks.

If $e>0$, the $x$-coordinates already transform diagonally by
Lemma~\ref{lem: linear constant action}. If $e=0$, the normalized
representatives act on $\CC x_0\oplus\CC x_1$ by commuting
finite-order matrices, so a single constant change of $x_0,x_1$
diagonalizes them simultaneously. These changes of the $t$- and
$x$-coordinates preserve normal form. We obtain
\eqref{eq: normalized diagonal action}, whose representative is unique
by the normalization above and fixes $P$, since it fixes $z^2$.
\end{proof}

\subsection{Preparation for the abelian and cyclic bounds}
For \(v_0,\ldots,v_n\in \RR^n\), define the normalized volume of the simplex $T=\operatorname{conv}(v_0,\ldots,v_n)$ to be
\[
\operatorname{Vol}_{\mathrm{norm}}(T):=\left|\det\bigl(v_1-v_0,\ldots,v_n-v_0\bigr)\right|.
\]
For a
polytope $\mathcal P\subset\RR^n$, write $\Delta(\mathcal P)$ for the largest normalized
volume of a simplex with vertices in $\mathcal P$, that is,
\[
\displaystyle
\Delta(\mathcal P)=
\max_{v_0,\ldots,v_n\in\mathcal P}
\left|\det\bigl(v_1-v_0,\ldots,v_n-v_0\bigr)\right|.
\]

\begin{lemma}[Exponent support lattices]\label{lem: support lattice}
Let $f=\sum_{v\in\mathcal S}c_vu^v$ be a Laurent polynomial,
where  $\mathcal S = \{v\in \ZZ^n\mid c_v\neq 0\}$ denotes its exponent vectors. Put
$L=\langle v-v_0:v\in\mathcal S\rangle\subset\ZZ^n$, where
$v_0\in\mathcal S$ is some fixed element. Define
\[
T_f:=\left\{
\lambda=(\lambda_1,\ldots,\lambda_n)\in(\CC^*)^n
\;\middle|\;
\begin{gathered}
f(\lambda_1u_1,\ldots,\lambda_nu_n)=c_\lambda f(u_1,\ldots,u_n)\\
\text{for some }c_\lambda\in\CC^*
\end{gathered}
\right\}.
\]
Thus $T_f$ consists of the diagonal substitutions that preserve $f$
up to multiplication by a nonzero scalar. Then there is a natural
identification
\[
 T_f\cong\operatorname{Hom}(\ZZ^n/L,\CC^*).
\]
If $T_f$ is finite and $\mathcal S\subset\mathcal P$, then
\[
 |H|\leq|T_f|=[\ZZ^n:L]\leq\Delta(\mathcal P)
 \qquad\text{for every subgroup }H\subseteq T_f.
\]
\end{lemma}
\begin{proof}
For $\lambda=(\lambda_1,\ldots,\lambda_n)\in(\CC^*)^n$ and $v=(v_1,\dots,v_n)\in \ZZ^n$, write
$\lambda^v=\prod_{i=1}^n\lambda_i^{v_i}$. Comparing the coefficients
of the distinct monomials in $f(\lambda_1u_1,\ldots,\lambda_nu_n)$
and $c_\lambda f(u_1,\ldots,u_n)$ shows that
\[
\lambda\in T_f
\quad\Longleftrightarrow\quad
\lambda^v=\lambda^{v_0}\ \text{for every }v\in\mathcal S
\quad\Longleftrightarrow\quad
\lambda^\ell=1\ \text{for every }\ell\in L.
\]
Identifying $(\CC^*)^n$ with $\operatorname{Hom}(\ZZ^n,\CC^*)$
via $\lambda\mapsto(v\mapsto\lambda^v)$, these are precisely the
characters that factor through $\ZZ^n/L$. This proves
$T_f\cong\operatorname{Hom}(\ZZ^n/L,\CC^*)$.

If $\operatorname{rank}L=r$, the structure theorem for finitely
generated abelian groups gives
\[
\ZZ^n/L\cong\ZZ^{n-r}\oplus
\bigoplus_{i=1}^r\ZZ/d_i\ZZ,
\qquad
T_f\cong(\CC^*)^{n-r}\times\prod_{i=1}^r\mu_{d_i},
\]
where $\mu_{d_i}$ is the group of $d_i$-th roots of unity.
Thus $T_f$ is finite exactly when $r=n$, and in that case
\[
|T_f|=\prod_{i=1}^n d_i=[\ZZ^n:L].
\]

Assume now that $T_f$ is finite and $\mathcal S\subset\mathcal P$.
Since the differences $v-v_0$ span $\QQ^n$, choose
$v_1,\ldots,v_n\in\mathcal S$ such that $v_1-v_0,\ldots,v_n-v_0$
are linearly independent, and set
$L'=\sum_{i=1}^n\ZZ(v_i-v_0)\subseteq L$. Then
\[
\begin{aligned}
|H|\leq |T_f|=[\ZZ^n:L]
&\leq[\ZZ^n:L']\\
&=\left|\det(v_1-v_0,\ldots,v_n-v_0)\right|
\leq\Delta(\mathcal P).
\end{aligned}
\]
Here the last inequality follows directly from the definition of
$\Delta(\mathcal P)$, since $v_0,\ldots,v_n\in\mathcal P$.
\end{proof}

For the action \eqref{eq: normalized diagonal action}, every occurring
term
\[
 t_0^k t_1^{a(d_0-d)+b(2d-d_0)-k}x_0^a x_1^b y^c,
 \qquad a+b+2c=10,
\]
gives the relation $\tau^k\alpha^a\beta^b=1$. Thus its exponent
$v=(a,b,k)$ belongs to
\begin{equation}\label{eq: support polytope}
 \mathcal P_{d,d_0}=\{(a,b,k):a,b\geq0,\ a+b\leq10,
       \ 0\leq k\leq a(d_0-d)+b(2d-d_0)\}.
\end{equation}
The first three inequalities give
\[
0\leq a,b\leq10.
\]
Moreover, since \(d_0\leq3d/2\), we have \(d_0-d\leq2d-d_0\), so
\[
k\leq a(d_0-d)+b(2d-d_0)
\leq(a+b)(2d-d_0)
\leq10(2d-d_0).
\]
Therefore
\[
\mathcal P_{d,d_0}
\subseteq
[0,10]^2\times[0,10(2d-d_0)].
\]
Consider the full group of normalized diagonal automorphisms 
\[
D_X:=\left\{
(\tau,\alpha,\beta)\in(\CC^*)^3
\;\middle|\;
\begin{gathered}
P(\tau t_0,t_1,\alpha x_0,\beta x_1,y,z)\\
=P(t_0,t_1,x_0,x_1,y,z)
\end{gathered}
\right\}.
\]
 where $P$ is the defining
polynomial of $X$ in normal form.
Here $(\tau,\alpha,\beta)$ represents the automorphism
\eqref{eq: normalized diagonal action}; the multiplier of $P$ is
necessarily one because $z^2$ is fixed. More explicitly, $\mathcal S$ is the set of triples $(a,b,k)$ arising from
the nonzero monomials of $P-z^2-y^5$. The terms $z^2$ and $y^5$ are fixed
reference terms and both project to zero. Thus
\[
 D_X=\operatorname{Hom}\bigl(\ZZ^3/\langle\mathcal S\rangle,\CC^*\bigr).
\]
Since $X$ is of general type, $D_X$ is finite; hence $\mathcal S$
spans $\QQ^3$. In particular, every independent triple from
$\mathcal S$ has determinant of absolute value at least $|D_X|$.
The actual support also satisfies the integral restrictions
$a+b\in\{4,6,8,10\}$ and $k\in\ZZ$; the real polytope
\eqref{eq: support polytope} is a convenient relaxation.

\begin{lemma}[Determinant gap]\label{lem: determinant gap}
In the parameter range \eqref{eq: d and d_0} for $d$ and $d_0$, put
\[
 B(d,d_0)=
 \begin{cases}
 \displaystyle\frac{1000(2d-d_0)^2}{3d-2d_0},&d_0\leq d,\\[4pt]
 1000(2d-d_0),&d_0\geq d.
 \end{cases}
\]
Then $|D_X|\leq B(d,d_0)\leq1225d$. If $d_0>d/4$, then
$B(d,d_0)<1225d-70$.

At $d=4r$, $d_0=r$, set $N=70r$ and
\[
 U=(0,10,0),\quad V=(0,10,N),\quad W=(7,3,0).
\]
The polytope $\mathcal P_{d,d_0}$ is $\operatorname{conv}\{0,U,V,W\}$, with determinant
$70N$. Any triple of points in this polytope containing a nonzero lattice
point other than $U,V,W$ has absolute determinant at most $70(N-1)$.
If the support is exactly $\{U,V,W\}$, then
\[
 D_X\cong C_N\times C_{70},\qquad \exp(D_X)=N.
\]
where $\exp(D_X)$ denotes the exponent of finite group $D_X$.
\end{lemma}
\begin{proof}
For $d_0\leq d$, the nonzero vertices of \eqref{eq: support polytope} are
\[
 (0,10,0),\quad (0,10,10(2d-d_0)),\quad
 \left(\frac{10(2d-d_0)}{3d-2d_0},
       \frac{10(d-d_0)}{3d-2d_0},0\right).
\]
Their determinant is $B(d,d_0)$. For $d_0\geq d$, the vertices of $\mathcal P_{d,d_0}$ are
\[
 0,\ (10,0,0),\ (10,0,10(d_0-d)),\
 (0,10,0),\ (0,10,10(2d-d_0)),
\]
and the largest determinant is again $B(d,d_0)$.
Lemma~\ref{lem: support lattice} proves the first bound. For
$q=d_0-d/4>0$ and $d_0<d$, integrality gives $q\geq1/4$, and
\[
 1225d-B(d,d_0)
 =\frac{q(1050d-1000q)}{\frac52d-2q}
 \geq300q\geq75.
\]
For $d_0\geq d$, use $B(d,d_0)\leq1000d<1225d-70$.

Now suppose $d=4r$ and $d_0=r$, and recall that $N=70r$.
Every lattice point $v=(a,b,k)$ in
$\mathcal P_{4r,r}=\operatorname{conv}\{0,U,V,W\}$ has a unique
barycentric decomposition
\[
v=\lambda_0\,0+\lambda_U U+\lambda_V V+\lambda_W W,
\qquad
\lambda_0+\lambda_U+\lambda_V+\lambda_W=1,
\]
with all four coefficients nonnegative. Comparing coordinates gives
\[
a=7\lambda_W,\qquad
b=10\lambda_U+10\lambda_V+3\lambda_W,\qquad
k=N\lambda_V.
\]
Solving these equations yields
\[
\begin{aligned}
\lambda_U&=\frac{r(7b-3a)-k}{N},
&\lambda_V&=\frac{k}{N},\\
\lambda_W&=\frac a7=\frac{10ra}{N},
&\lambda_0&=1-\frac{a+b}{10}
=\frac{N-7r(a+b)}{N}.
\end{aligned}
\]
Since $a,b,k$ are integers, all four coefficients are multiples of
$1/N$. If $v$ is not a vertex, none of them equals one, so
$\max\{\lambda_U,\lambda_V,\lambda_W\}\leq1-1/N$.
Maximizing over the other two vectors at vertices gives
\begin{equation}\label{eq: barycentric gap}
 |\det(v,v_2,v_3)|\leq70N\max_i\lambda_i\leq70(N-1).
\end{equation}
Finally, suppose that the projected support
$\mathcal S$ of $P-z^2-y^5$ is exactly $\{U,V,W\}$. The corresponding monomials
$t_1^Nx_1^{10}$, $t_0^Nx_1^{10}$, and $x_0^7x_1^3$
impose the relations
\[
\beta^{10}=1,\qquad
\tau^N\beta^{10}=1,\qquad
\alpha^7\beta^3=1.
\]
Using the first relation, the second simplifies to $\tau^N=1$.
The two relations \(\beta^{10}=1\) and \(\alpha^7\beta^3=1\) have Smith invariants $(1,70)$, so
$D_X\cong C_N\times C_{70}$; since $70\mid N$, its exponent is $N$.
\end{proof}

\begin{lemma}[The noncyclic base case]\label{lem: noncyclic base}
If $A\subset\Aut(X)$ is an abelian subgroup and $A(\PP^1)$ is noncyclic, then
$|A|\leq400$.
\end{lemma}
\begin{proof}
A finite abelian subgroup of $\Aut(\PP^1)\cong\PGL_2(\CC)$ is cyclic or $C_2^2$, so the
base image $A(\PP^1)$ has order four. Apply Lemma~\ref{lem: diagonalization} to
the kernel $A_{\PP^1}$. Since $A_{\PP^1}$ acts trivially on the base, its normalized
representatives as in Lemma~\ref{lem: diagonalization}  have $\tau=1$. Thus each occurring monomial imposes
the relation $\alpha^a\beta^b=1$, so only the projected exponent
$(a,b)$ matters. The weighted-degree condition $a+b+2c=10$ implies
$a,b\geq0$ and $a+b\leq10$; hence these exponents lie in the triangle
$\operatorname{conv}\{(0,0),(10,0),(0,10)\}$. Its maximal
determinant is $100$, so Lemma~\ref{lem: support lattice} gives
$|A_{\PP^1}|\leq100$, and $|A|\leq4\cdot100$.
\end{proof}

\subsection{The sharp bounds and their equality cases}
We record the two examples together with the facts needed for sharpness.

\begin{example}\label{ex: abelian champion}
For $d=4r$, $d_0=r$, $r\geq2$, and $N=70r$, take
\begin{equation}\label{eq: abelian champion}
 X_A:\quad z^2+y^5+x_0^7x_1^3+(t_0^N+t_1^N)x_1^{10}=0.
\end{equation}
The singular locus of $X_A$ is the section
\[
\Gamma=\{x_1=y=z=0\}\subset X_A,
\qquad \Gamma\cong\PP^1.
\]
Near any point of $\Gamma$, choose an open neighborhood
$U\subset\PP^1$ of its image, with coordinate $t$, and a local
product presentation
\[
f_{\FF}^{-1}(U)\cong U\times\PP(1,1,2,5).
\]
Use $x_0,x_1,y,z$ for the corresponding fiber coordinates.
Since $x_0\neq0$ along $\Gamma$ and has fiber weight one, we may
normalize $x_0=1$. On this chart, writing $u=x_1$, the equation becomes
\[
z^2+y^5+u^3+a(t)u^{10}=0,
\]
where $a(t)$ is the local coefficient of $x_1^{10}$.
The analytic coordinate change $u'=u(1+a(t)u^7)^{1/3}$ transforms it
into $z^2+y^5+(u')^3=0$. Thus, along $\Gamma$, $X_A$ is locally
analytically a Du Val $E_8$ surface singularity times a smooth curve.
It is smooth away from $\Gamma$.

If $\zeta$ is primitive of order $N$, the automorphisms
\[
\begin{aligned}
 \alpha &: (t_0,t_1,x_0,x_1,y,z)\mapsto(t_0,\zeta t_1,x_0,x_1,y,z),\\
 \beta &: (t_0,t_1,x_0,x_1,y,z)\mapsto
 (t_0,t_1,x_0,\zeta^{10r}x_1,\zeta^{6r}y,\zeta^{15r}z)
\end{aligned}
\]
generate $A\cong C_N\times C_{70}$. In particular,
\[
 |A|=4900r=1225d
       =\frac{1225}{4}K_X^3+\frac{3675}{2}.
\]
One can show that the full group is $(C_N\times C_{70})\rtimes\langle\iota\rangle$,
where $\iota$ interchanges $t_0,t_1$ and
\[
 \iota^2=1,\qquad \iota\beta\iota^{-1}=\beta,\qquad
 \iota\alpha\iota^{-1}=\beta\alpha^{-1}.
\]
\end{example}

\begin{example}\label{ex: cyclic champion}
With the same parameters, take
\begin{equation}\label{eq: cyclic champion}
 X_C:\quad z^2+y^5+x_0^7x_1^3+
 t_0(t_0^{N-1}+t_1^{N-1})x_1^{10}=0.
\end{equation}
As in Example~\ref{ex: abelian champion}, the singular locus is the
section $\Gamma=\{x_1=y=z=0\}\cong\PP^1$. Along $\Gamma$, the local
equation is $z^2+y^5+u^3+a(t)u^{10}=0$, which is analytically
equivalent to $z^2+y^5+(u')^3=0$. Thus $X_C$ has a transverse
Du Val $E_8$ singularity at every point of $\Gamma$ and is smooth
elsewhere.

For primitive roots $\epsilon,\eta$ of orders $N-1,70$, respectively,
\[
 (t_0,t_1,x_0,x_1,y,z)\mapsto
 (t_0,\epsilon t_1,\eta x_0,\eta^{21}x_1,y,z)
\]
generates $\Aut(X_C)\cong C_{70(N-1)}$. Consequently,
\[
 |\Aut(X_C)|=1225d-70
       =\frac{1225}{4}K_X^3+\frac{3535}{2}.
\]
\end{example}

\begin{rmk}\label{rmk: champion moduli}
For $r\geq2$, the canonical models of $X_A$ and $X_C$ in
Examples~\ref{ex: abelian champion} and \ref{ex: cyclic champion}
lie in the stratum $V^0_{4r}(r)$ of the coarse moduli space
$\mathcal M_{16r-6,\,12r-2}$ of canonical threefolds with
$K^3=16r-6$ and $p_g=12r-2$. In the notation of \cite{CHPZ24},
its closure is an irreducible component of maximal dimension, and
\[
 \dim\overline{V^0_{4r}(r)}
 =\dim\mathcal M_{16r-6,\,12r-2}=620r+16
\]
by \cite[Theorem~1.1(3), Proposition~6.5 and Theorem~6.9(3)]{CHPZ24}.

Both fibrations are isotrivial: their general fibers are isomorphic to
\[
 S=\{x_0^7x_1^3+x_1^{10}+y^5+z^2=0\}\subset\PP(1,1,2,5),
\]
the surface constructed by J\'anos Koll\'ar~\cite[Appendix, Example~A.2]{CCJ20}.
Indeed, whenever the coefficient
of $x_1^{10}$ in either example is nonzero, rescaling $x_0,x_1$
normalizes it to one while preserving the coefficient of $x_0^7x_1^3$.
\end{rmk}

The following proposition explains the relation between the equality examples
in dimensions one, two and three.
\begin{prop}\label{prop: equality surface and curve}
Let $X=X_A$ and let $A\cong C_{70}\times C_{70r}$ be the abelian
group in Example~\ref{ex: abelian champion}, with $r\geq2$.
There is an $A$-invariant chain
\[
 C=\{x_0=y=0\}\subset S=\{x_0=0\}\subset X,
\]
where $S$ is the smooth minimal surface constructed by Zhi-Jie Chen~\cite[Example~5.7]{Che94}
and by Xin L\"u and Sheng-Li Tan~\cite[Example~4.1]{LT25} in the genus-two
case, with parameter $n=7r$.
The curve $C$ is smooth, and
\[
 K_S^2=56r-8,\qquad g(C)=35r-1.
\]
Restriction gives surjections
\[
 A\cong C_{70}\times C_{70r}
 \longrightarrow G\cong C_{10}\times C_{70r}
 \longrightarrow B\cong C_2\times C_{70r},
\]
with kernels $C_7$ and $C_5$, respectively; both maps split.
The induced groups attain the surface and curve bounds:
\[
 |G|=\frac{25}{2}K_S^2+100,\qquad |B|=4g(C)+4.
\]
\end{prop}
\begin{proof}
Put $n=7r$. The equation of $S$ is
\[
 z^2+y^5+(t_0^{10n}+t_1^{10n})x_1^{10}=0,
\]
where $(x_1,y,z)$ have base weights $(-n,0,0)$ and fiber weights
$(1,2,5)$. The quotient by the involution $z\mapsto-z$ is
$T=\FF_{2n}$, with fiber coordinates $[a:b]=[x_1^2:y]$.
Write $H_T$ for the tautological class and $F_T$ for a ruling fiber,
so that $H_T^2=2n$, $H_TF_T=1$, and $F_T^2=0$.
The double cover $q\colon S\to T$ is branched along $E+D$, where
\[
\begin{gathered}
 E=\{a=0\}\sim H_T-2nF_T,\qquad
 D=\{b^5+(t_0^{10n}+t_1^{10n})a^5=0\}\sim5H_T,\\
 E+D\sim2L,\qquad L=3H_T-nF_T.
\end{gathered}
\]
The curve $D$ is smooth, since the binary form $t_0^{10n}+t_1^{10n}$ has simple zeros,
and it is disjoint from $E$. Thus this is the smooth double-cover
model in \cite[Example~5.7]{Che94} and
\cite[Example~4.1]{LT25}. The canonical divisor formula gives
\[
 K_S=q^*(K_T+L)=q^*\bigl(H_T+(n-2)F_T\bigr),
 \qquad K_S^2=8n-8.
\]
Since $n>2$, $K_S$ is ample, so $S$ is minimal.
It also avoids the singular section of $X$.

The section $J=\{b=0\}\sim H_T$ meets $D$ transversely at its
$10n$ points over the zeros of $t_0^{10n}+t_1^{10n}$ and is
disjoint from $E$. Hence $C=q^{-1}(J)$ is a smooth connected
double cover of $\PP^1$, branched at these $10n$ points. On the
affine chart $t_1=x_1=1$, its equation is
\[
 C:\quad z^2+t^{10n}+1=0.
\]
At infinity, $s=t^{-1}$ and $v=z/t^{5n}$ give
$v^2+1+s^{10n}=0$, with two smooth unramified points.
Riemann--Hurwitz and the projection formula yield
\[
\begin{gathered}
 g(C)=5n-1,\qquad C\sim q^*H_T,\\
 C^2=4n,\qquad K_SC=6n-4,\qquad
 \deg K_C=(K_S+C)C=10n-4.
\end{gathered}
\]

On $t_1=x_1=1$, the threefold equation is
$z^2+y^5+x_0^7+t^{70r}+1=0$. Independent rotations of
$z,y,x_0,t$ give
\[
 A=\mu_2\times\mu_5\times\mu_7\times\mu_{70r}.
\]
These rotations extend to the homogeneous coordinates.
Restriction to $S$ removes the $\mu_7$ factor, and restriction
from $S$ to $C$ removes the $\mu_5$ factor. The remaining factors
act faithfully and provide the splittings. In particular,
$|B|=140r=4g(C)+4$, attaining the sharp bound of Colin Maclachlan~\cite{Mac65}
for abelian automorphism groups of curves.

Finally, the preceding adjunction calculation and
$K_X^3=16r-6$ give
\[
 \deg K_C=\frac54K_S^2+6,\qquad
 K_S^2=\frac72K_X^3+13.
\]
Consequently,
\[
\begin{aligned}
 |G|&=5|B|=5\bigl(2\deg K_C+8\bigr)
      =\frac{25}{2}K_S^2+100,\\
 |A|&=7|G|=7\left(\frac{25}{2}K_S^2+100\right)
      =\frac{1225}{4}K_X^3+\frac{3675}{2}.
\end{aligned}
\]
For $r=2$, these statements concern the toric model $X(8,2)$;
its canonical contraction is understood when passing to the
canonical model.
\end{proof}

\begin{thm}\label{thm: abelian}
Let $X=X(d,d_0)$ be as in Section~\ref{sec: (1,2)-fibration} and let
$A\subset\Aut(X)$ be an abelian subgroup. Then $|A|\leq1225d$.
Equality forces $d=4r$, $d_0=r$, $r\geq2$, and $X\cong X_A$ of
Example~\ref{ex: abelian champion}; conversely, $X_A$ admits such an abelian group of automorphisms.
\end{thm}
\begin{proof}
If the base image is noncyclic, Lemma~\ref{lem: noncyclic base} gives
$|A|\leq400<1225d$. Otherwise Lemma~\ref{lem: diagonalization} puts
$A$ in $D_X$, and Lemma~\ref{lem: determinant gap} gives the bound.
Equality forces $d_0=d/4$. Suppose that the support $\mathcal S$ contains a point
$v\notin\{U,V,W\}$. Since $v\neq0$ and $\mathcal S$ spans $\QQ^3$,
we can choose $v_2,v_3\in\mathcal S$ such that $v,v_2,v_3$ are
linearly independent. The lattice-index bound and
\eqref{eq: barycentric gap} then give
\[
|A|\leq |D_X|
\leq |\det(v,v_2,v_3)|
\leq 70(N-1)
<70N=1225d,
\]
contradicting equality. Thus $\mathcal S=\{U,V,W\}$. Rescaling the three nonzero coefficients gives
\eqref{eq: abelian champion}, which attains equality.
\end{proof}

\begin{thm}\label{thm: cyclic}
Let $X=X(d,d_0)$ be as in Section~\ref{sec: (1,2)-fibration} and let $C\subset\Aut(X)$ be a cyclic subgroup.
Then
\[
 |C|\leq1225d-70.
\]
The bound is attained by some cyclic subgroup
of $\Aut(X)$ if and only if $d=4r$, $d_0=r$, $r\geq2$, and
$X$ is isomorphic to $X_C$ of Example~\ref{ex: cyclic champion}.
\end{thm}
\begin{proof}
By Lemma~\ref{lem: diagonalization}, after a choice of coordinates,
$C\subset D_X$. Lemma~\ref{lem: determinant gap} gives a strict
bound unless $d_0=d/4$. In that case, write $d=4r$, $d_0=r$, and
$N=70r$. A nonvertex in the support $\mathcal S$ gives
$|C|\leq70(N-1)=1225d-70$ by \eqref{eq: barycentric gap}.
If there is no nonvertex in $\mathcal S$, the same lemma gives
$|C|\leq\exp(D_X)=N<70(N-1)$.
Example~\ref{ex: cyclic champion} shows that the bound is attained
for every $r\geq2$.

Suppose now that equality holds. The preceding argument forces
$d_0=d/4$, and the support $\mathcal S$ must contain a nonvertex $v$ of $\mathcal P$. Extending $v$ to an independent triple in
\eqref{eq: barycentric gap} forces $\max_i\lambda_i=1-1/N$.
The displayed barycentric formulas show that the only possibilities are
\[
 U_1=(0,10,1),\qquad V_1=(0,10,N-1).
\]
In fact, $\lambda_W=a/7$ cannot equal $1-1/N$, and either other equality forces
$a=0$, $b=10$. Thus
$\mathcal S\subset\{U,V,W,U_1,V_1\}$. Exchanging $t_0,t_1$, we may assume
$V_1\in\mathcal S$. Since every point of $\{U,V,W,U_1,V_1\}$ except $W$ lies in
the plane $\{a=0\}$, the condition that $\mathcal S$ spans $\QQ^3$
forces $W\in\mathcal S$,  whereas
\[
 |\det(W,V_1,V)|=70,\qquad
 |\det(W,V_1,U_1)|=70(N-2)
\]
exclude $V,U_1$. Again $\langle \mathcal S\rangle_{\mathbb Q}=\QQ^3$ forces $U\in \mathcal S$, so
$\mathcal S=\{W,U,V_1\}$. Rescaling its three coefficients and
exchanging $t_0,t_1$ gives \eqref{eq: cyclic champion}.
\end{proof}

\subsection{Small geometric genus and the canonical model}
We now pass from the toric models to all threefolds on the 
Noether line, including $p_g<23$.

\begin{lemma}\label{lem: equivariant canonical reduction}
Let $Z$ be a canonical model with
$K_Z^3=\frac43p_g(Z)-\frac{10}{3}$ and $p_g(Z)\geq5$.
Then $p_g(Z)=3d-2$ for an integer $d\geq3$, and there is a crepant
morphism $p\colon X(d,d_0)\to Z$ with
\[
 \max\{2,d/4\}\leq d_0\leq3d/2,
 \qquad \Aut(Z)\cong\Aut(X(d,d_0)).
\]
For $d_0\geq3$, the morphism $p$ is an isomorphism; $d_0=2$ can
occur only for $3\leq d\leq8$.
\end{lemma}
\begin{proof}
The numerical assertion and the crepant simple fibration follow from
\cite[Theorem~2.2, Corollary~4.4 and Theorem~5.2]{CHPZ24}, with
$\nu(Z):=6K_Z^3-8p_g(Z)+20=0$ (the invariant denoted by $N$ in that reference). The parameter range and positivity follow
from \cite[Proposition~1.6, Lemma~1.8 and \S1.3]{CP23} and \cite[Propositions~5.5, 5.8 and 5.9]{CHPZ24}.
The canonical image has its intrinsic ruling: either a Hirzebruch
surface with distinguished polarization, or a rational normal cone,
as in Lemma~\ref{lem: AutX preserve (1,2)-fibration}.
Thus every automorphism of $Z$ preserves $Z\dashrightarrow\PP^1$.

The map $(p,f)\colon X(d,d_0)\to Z\times\PP^1$ contracts no curve:
a $p$-exceptional curve has canonical degree zero, whereas a curve in
an $f$-fiber has positive canonical degree by relative ampleness.
It is therefore finite and birational onto the graph, so $X(d,d_0)$
is its normalization. Every automorphism of $Z$ lifts functorially;
conversely, every automorphism of $X(d,d_0)$ descends through its
canonical ring. This proves the group isomorphism.
\end{proof}

\begin{lemma}\label{lem: genus four}
If $Z$ is a canonical model with $p_g(Z)=4$, $K_Z^3=2$, then every
abelian subgroup $A\subset\Aut(Z)$ has order at most $2000$.
\end{lemma}
\begin{proof}
By \cite[Theorem~1.6]{CHJ25}, the canonical ring has one of two forms:
\[
\begin{array}{ll}
 \mathrm{I}:& Z_{10}\subset\PP(1,1,1,1,5),\quad z^2+f_{10}(x)=0;\\
 \mathrm{II}:& Z_{2,10}\subset\PP(1,1,1,1,2,5),\quad
 q_2(x)=0,\quad z^2+f_{10}(x,y)=0.
\end{array}
\]
where $x=(x_0,x_1,x_2,x_3)$ with $\deg x_i=1$, $\deg y=2$, and $\deg z=5$; $q_2$ and $f_{10}$ are weighted homogeneous polynomials of degrees $2$ and $10$ respectively. We may choose $f_{10}$ to be semi-invariant under the action of $\Aut(Z)$.

The finite abelian group $A$ acts naturally on the canonical ring
$R=\bigoplus_{m\geq0}H^0(Z,mK_Z)$. Choose the degree-one
coordinates $x_0,\ldots,x_3$ as eigenvectors for this genuine linear
action.

The subspaces
$B_m=\sum_{i=1}^{m-1}R_iR_{m-i}$ are $A$-invariant.
In Type II, choose $y$ in an $A$-invariant complement to $B_2$ in
$R_2$; in both types choose the extra generator $z$ in an
$A$-invariant complement to $B_5$ in $R_5$.
These complements exist by averaging, and are one-dimensional,
so $y$ and $z$ are eigenvectors. The unique quadratic relation
$q_2$ in Type II is then semi-invariant.

Let $T=\PP^3$ in Type I and
$T=(q_2=0)\subset\PP(1,1,1,1,2)$ in Type II, and let $G$ be the
image of $A\rightarrow\Aut(T)$. The equivariant presentation above
makes the double cover $Z\rightarrow T$ $A$-equivariant. Its deck
group is generated by the covering involution $\iota$, so
\[
 1\longrightarrow A\cap\langle\iota\rangle
 \longrightarrow A\longrightarrow G\longrightarrow1,
 \qquad |A|\leq2|G|.
\]
Here $\iota$ need not belong to $A$. The group $G$ is abelian
and preserves the branch locus of $Z\rightarrow T$.

\emph{Type I.} The eigenvector coordinates chosen above make $G$
a diagonal group on $\PP^3$, and $f_{10}$ is semi-invariant.
On the affine chart \(x_0\ne0\), put \(u_i=x_i/x_0\) for \(i=1,2,3\). Since \(f_{10}\) is homogeneous of degree ten, every monomial \(u_1^a u_2^b u_3^c\) occurring in \(f_{10}(1,u_1,u_2,u_3)\) satisfies \(a,b,c\ge0\) and \(a+b+c\le10\). Thus its exponent support is contained in the simplex
\[
\mathcal P=\operatorname{conv}\{(0,0,0),(10,0,0),(0,10,0),(0,0,10)\}.
\]
The full diagonal stabilizer of $f_{10}$ up to scalar acts
faithfully on $\PP^3$. Each such scaling lifts to $Z$ by scaling
$z$ by a square root of the multiplier of $f_{10}$. Since
$\Aut(Z)$ is finite, this stabilizer is finite. The lattice
generated by the support differences therefore has rank three. The normalized volume of a tetrahedron with
vertices in $\mathcal P$ is at most $10^3=1000$, so
Lemma~\ref{lem: support lattice} gives $|G|\leq1000$ and
$|A|\leq2000$.

\emph{Type II.} By averaging the orbit $A\cdot f_{10}$, we may assume that $f_{10}$ is semi-invariant under the action of $A$.
On the chart $x_0\ne0$, put
\[
 u_i=x_i/x_0\quad(1\leq i\leq3),\qquad w=y/x_0^2.
\]
The group $G$ acts faithfully by diagonal substitutions in
$(u_1,u_2,u_3,w)$.

Let $\mathcal S_2$ and $\mathcal S_{10}$ be the
exponent supports of $q_2(1,u_1,u_2,u_3)$ and
$f_{10}(1,u_1,\allowbreak u_2,u_3,w)$, respectively. Weighted homogeneity of $q_2$ and $f_{10}$ gives
\[
 \mathcal S_2\subset2\Sigma,\qquad
 \mathcal S_{10}\subset10\Sigma,\qquad
 \Sigma=\{(a,b,c,d)\in\RR_{\geq0}^4:a+b+c+2d\leq1\}.
\]
Set
\[
 L=\langle v-v':v,v'\in\mathcal S_j,\ j\in\{2,10\}\rangle
 \subset\ZZ^4.
\]
By the coefficient comparison in Lemma~\ref{lem: support lattice},
the full diagonal group preserving both polynomials up to
respective scalars is
$\mathcal T=\operatorname{Hom}(\ZZ^4/L,\CC^*)$, and $G\subseteq\mathcal T$.
Every element of $\mathcal T$ extends to a weighted coordinate
scaling preserving $q_2$ and $f_{10}$ up to scalars, and hence lifts
to an automorphism of $Z$ by suitably scaling $z$. Since $Z$ is of general type, $\mathcal T$ is finite. Therefore
$\operatorname{rank}L=4$ and $|G|\leq[\ZZ^4:L]$.

Since $q_2$ is irreducible, $\mathcal S_2$ contains at least two
points. Choose a nonzero difference $\ell_1$ from $\mathcal S_2$
and extend it to four linearly independent support differences
$\ell_1,\ldots,\ell_4$ from the two polynomials. Then
\[
 [\ZZ^4:L]\leq|\det(\ell_1,\ldots,\ell_4)|
 \leq\frac{2\cdot10^3}{2}=1000.
\]
To see the last inequality, set
\[
 D=\operatorname{diag}(1,1,1,2),\qquad
 \Sigma_0=D\Sigma=\operatorname{conv}(e_0,e_1,\ldots,e_4),
 \qquad e_0=0,
\]
where $e_1,\ldots,e_4$ are the standard basis vectors of $\RR^4$.
Since $2\Sigma\subset10\Sigma$, we may write
\[
 \ell_i=d_i(v_i-w_i),\qquad v_i,w_i\in\Sigma,
 \qquad (d_1,d_2,d_3,d_4)=(2,10,10,10).
\]
Put $p_i=Dv_i$ and $r_i=Dw_i$, so that $p_i,r_i\in\Sigma_0$.
By multilinearity,
\[
\begin{aligned}
 \bigl|\det(p_1-r_1,\ldots,p_4-r_4)\bigr|
 &\leq\max_{a_i,b_i\in\{0,\ldots,4\}}
 \bigl|\det(e_{a_1}-e_{b_1},\ldots,e_{a_4}-e_{b_4})\bigr|\\
 &\leq1.
\end{aligned}
\]
Indeed, each determinant on the right is $\pm1$ if the four edges
$\{a_i,b_i\}$ form a tree on $\{0,\ldots,4\}$, and is zero otherwise.
As $\det D=2$, it follows that
\[
 \bigl|\det(\ell_1,\ldots,\ell_4)\bigr|
 =\frac{d_1d_2d_3d_4}{\det D}
 \bigl|\det(p_1-r_1,\ldots,p_4-r_4)\bigr|
 \leq\frac{2\cdot10^3}{2}=1000.
\]
Consequently, $|A|\leq2|G|\leq2000$.
\end{proof}

\begin{cor}\label{cor: all Noether line}
Let $X$ be a minimal threefold of general type on the
Noether line: $K_X^3= \frac{4}{3}p_g(X)-\frac{10}{3}$. For every abelian subgroup $A\subset\Bir(X)$ and cyclic subgroup
$C\subset\Bir(X)$,
\[
 |A|\leq\frac{1225}{4}K_X^3+\frac{3675}{2},\qquad
 |C|\leq\frac{1225}{4}K_X^3+\frac{3535}{2}.
\]
An abelian, respectively cyclic, subgroup attains equality on $X$
if and only if $p_g(X)=12r-2$, $r\geq2$, and the canonical model
of $X$ is that of $X_A(4r,r)$, respectively $X_C(4r,r)$.
\end{cor}
\begin{proof}
Pass to the canonical model $Z$, so $\Bir(X)=\Aut(Z)$.
The Noether equality and \cite[Theorems~1.1 and 1.3]{CHJ25} leave only
$p_g=4,7,10,\ldots$. For $p_g\geq7$, apply
Lemma~\ref{lem: equivariant canonical reduction} and
Theorems~\ref{thm: abelian}--\ref{thm: cyclic}. For $p_g=4$, use
$2000<2380<2450$ and Lemma~\ref{lem: genus four}.
The equality statements follow from
Lemma~\ref{lem: equivariant canonical reduction},
Theorems~\ref{thm: abelian} and \ref{thm: cyclic}, and the
strict estimate for $p_g=4$.
Examples~\ref{ex: abelian champion} and \ref{ex: cyclic champion}
give equality on canonical models, with the canonical contraction
understood for $r=2$.
\end{proof}

\begin{rmk}For completeness, for $r\geq3$ the equality examples also have smooth
minimal representatives carrying the same full automorphism groups.
Indeed, their singularities are analytically products of an $E_8$
surface singularity with a smooth curve, as verified above. Repeatedly
blow up the reduced singular locus. Locally this is the product with
the curve of the sequence of blowups of the singular points of a Du
Val surface; the sequence terminates in a smooth surface, with only
Du Val singularities at intermediate stages
\cite[Tag~0BGE]{Stacks}. Thus the threefold centers at each stage
are disjoint smooth curves, and these globally defined blowups give
a projective smooth resolution $\pi\colon\widetilde X\to X_A$
or $X_C$. Locally each center has codimension three in a smooth
fourfold and the hypersurface has multiplicity two there. Adjunction
therefore gives discrepancy $3-1-2=0$ at every step, so
$K_{\widetilde X}=\pi^*K_X$.

Each center is intrinsic, hence every automorphism lifts through the
entire sequence. Conversely, any automorphism of $\widetilde X$
acts on its canonical ring and descends to $X$, which is its canonical
model for $r\geq3$. Descent is injective because $\pi$ is birational. 
Consequently $\Aut(\widetilde X)\cong\Aut(X)$,
$K_{\widetilde X}$ is nef and big, and
$K_{\widetilde X}^3=K_X^3$.
Letting $r\to\infty$ in the equality examples forces the slope
$1225/4$ in any bound with a constant intercept; equality forces the
respective intercepts at that slope. 
\end{rmk}

\section[An explicit bound for arbitrary threefolds]{An explicit bound for arbitrary threefolds of general type}
\label{sec: general explicit bound}
We now drop the Noether-line assumption and derive an explicit
linear bound for abelian subgroups of $\Bir(X)$ for arbitrary
minimal threefolds of general type. The argument combines
plurigenus estimates and uniform pluricanonical birationality
with Gang Xiao's bound.
\subsection{Pluricanonical maps of threefolds of general type}
We have the following inequality.
\begin{lemma}\label{lem: Noether type ineq}
 Let $X$ be a minimal threefold of general type. Then for any $m\ge 39$, we have
 $$
 (16m-7)P_m(X)\ge \frac{1}{12}m(m-1)(2m-1)K_X^3.
 $$
\end{lemma}
\begin{proof}
     By \cite[(3.14)]{EXPI}, we have 
    \begin{align}\label{eq: up bound of chi}
        \chi(\CO_X)\le 2P_5(X)+3P_6(X)+P_8(X)+P_{10}(X)+P_{12}(X)
    \end{align}
    By \cite[Theorem 1.1]{EXPII}, for any $k\ge 27$, we have $P_k(X)>0$.
    If $m\geq 39$ and $1\leq l\leq 12$, multiplication by a nonzero
    section of $(m-l)K_X$ gives an injection
    $H^0(X,lK_X)\hookrightarrow H^0(X,mK_X)$.  Thus
    $P_m(X)\ge P_l(X)$. Combined with \eqref{eq: up bound of chi}, for any $m\ge 39$, we have
    $$
    \chi(\CO_X)\le 8P_m(X).
    $$
    By \cite[Corollary 10.3]{Rei87}, we have
    $$
    P_m(X)\ge \frac{1}{12}m(m-1)(2m-1)K_X^3-(2m-1)\chi(\CO_X).
    $$
    It follows easily that, for $m\geq 39$,
    $$
 (16m-7)P_m(X)\ge \frac{1}{12}m(m-1)(2m-1)K_X^3.
 $$
The proof is completed.
\end{proof}

\subsection{Gang Xiao's result made explicit}
Let $X$ be a minimal threefold of general type, and $G\subset\Bir(X)$ an abelian subgroup. Suppose that $m_0$ is a positive integer such that the $m_0$-th canonical map of $X$ is birational:
$$
\varphi_{m_0}\colon X\dashrightarrow W_{m_0}\subseteq \PP^{P_{m_0}-1},
$$
where $W_{m_0}$ is the image of $\varphi_{m_0}$. We have
\begin{equation}\label{eq: bound d by vol}
d_{m_0}:=\deg W_{m_0}\leq (m_0K_X)^3 = m_0^3\vol(K_X).
\end{equation}

The action of $G$ on $H^0(X,m_0K_X)$ is a faithful linear
representation, and the pluricanonical map is equivariant for its
projectivization. Thus the estimate of Gang Xiao~\cite{Xiao96} applies
directly to $W_{m_0}$.

\begin{thm}\label{thm: Xiao explicit}
Let $m_0\geq 39$ such that $\varphi_{m_0}$ is birational. Then
\[
|G| \leq 2^{21}\cdot 3^8\cdot 5^3 \cdot \frac{m_0^9(16m_0-7)^3}{(m_0-1)^3(2m_0-1)^3} \vol(K_X)
\]
\end{thm}
\begin{proof}
By \cite[Theorem~2]{Xiao96} and \eqref{eq: bound d by vol}, we have
\begin{equation}\label{eq: Xiao rough bound}
    |G|\leq c\frac{d_{m_0}^4}{P_{m_0}^3} \leq c\frac{m_0^{12}\vol(K_X)^4}{P_{m_0}^3}.
\end{equation}
where $c = (4!)^2(5!)^3= 2^{15}\cdot 3^5\cdot 5^3 = 995328000$. By Lemma~\ref{lem: Noether type ineq}, we have
\begin{equation}\label{eq: vol vs Pm0}
    \frac{\vol(K_X)}{P_{m_0}} \leq \frac{12(16m_0-7)}{m_0(m_0-1)(2m_0-1)}.
\end{equation}
Combining \eqref{eq: Xiao rough bound} and \eqref{eq: vol vs Pm0}, we obtain the required bound for $|G|$.
\end{proof}
\begin{cor}\label{cor: rough bounds}
Let the notation be as above. Then 
\[
|G|\leq 2^{12}\cdot3^{17}\cdot 5^6\cdot 19^9\cdot 181^3\cdot \frac{1}{7^3\cdot113^3} \vol(K_X)\sim 3.2\times 10^{25} \vol(K_X). 
\]
\end{cor}
\begin{proof}
By \cite[Corollary 1.2]{Chen18}, we may take $m_0=57$ for any minimal threefold of general type.
Substituting into the bound of Theorem~\ref{thm: Xiao explicit}, we obtain the explicit bound of the corollary.
\end{proof}

The constant in Corollary~\ref{cor: rough bounds} is much larger
than the sharp constants on the Noether line established in
Section~\ref{sec: sharp Noether bounds}, but the estimate applies
uniformly to arbitrary minimal threefolds of general type.

\begingroup
\linespread{1}\selectfont

\endgroup
\bibliographystyle{amsplain}
\end{document}